\documentclass[11pt,a4paper]{article}
\usepackage[T1]{fontenc}
\usepackage{lmodern,microtype}
\usepackage[margin=27mm]{geometry}
\usepackage{xcolor}
\usepackage{amsmath,amssymb,amsthm,mathtools}
\usepackage[hidelinks]{hyperref}
\usepackage{bookmark}
\numberwithin{equation}{section}
\newtheorem{theorem}{Theorem}[section]
\newtheorem{proposition}[theorem]{Proposition}
\newtheorem{lemma}[theorem]{Lemma}
\newtheorem{corollary}[theorem]{Corollary}
\theoremstyle{remark}
\newcommand{\B}{\mathbb B}
\newcommand{\Sph}{\mathbb S}
\newcommand{\D}{\mathbb D}
\newcommand{\R}{\mathbb R}
\newcommand{\C}{\mathbb C}
\newcommand{\dd}{\,\mathrm d}

\DeclareMathOperator{\sgn}{sgn}

\allowdisplaybreaks[2]
\hypersetup{pdftitle={The Khavinson problem in harmonic Hardy spaces},pdfauthor={Adel Khalfallah and Miodrag Mateljevic}}
\title{The Khavinson problem in  harmonic Hardy spaces $h^p$, $1<p<\infty$}
\author{%
  Adel Khalfallah\thanks{%
    Department of Mathematics, King Fahd University of Petroleum
    \& Minerals, Dhahran 31261, Saudi Arabia.
    Corresponding author:
    \href{mailto:khelifa@kfupm.edu.sa}{\nolinkurl{khelifa@kfupm.edu.sa}}.
    ORCID: \href{https://orcid.org/0000-0003-0014-3370}{0000-0003-0014-3370}.}%
  \and
  Miodrag Mateljevi\'c\thanks{%
    Faculty of Mathematics, University of Belgrade,
    Studentski Trg 16, Belgrade, Serbia.
    ORCID: \href{https://orcid.org/0000-0002-9226-0023}{0000-0002-9226-0023}.}%
}
\date{}
\begin{document}
\maketitle
\begin{abstract}
Let $U=P[f]$ be the Poisson integral in the unit ball of $\R^n$,
$n\ge3$, of a real function $f\in L^p(\Sph^{n-1})$, $1<p<\infty$. We
prove that at every point $x\ne0$ the sharp constant
$c_{n,p}(x;\ell)$ in the estimate
$|D_\ell U(x)|\le c_{n,p}(x;\ell)\|f\|_p$ of the directional
derivative is a strictly increasing function of $|\ell\cdot x|$. Hence
the sharp constants for the radial derivative and for the gradient
coincide, and the radial directions are the only maximizing ones. This
solves the Khavinson problem of Kresin and Maz'ya for Poisson
integrals of $L^p$ functions in the ball for all $1<p<\infty$; the cases $p=1,2$ are due to
Kresin and Maz'ya, and the case $p=\infty$ to Liu. We express the sharp
constant as a one-dimensional integral and describe the extremal
functions. The proof reduces the problem to the convexity of a weighted
integral over the unit disc. A limiting argument
recovers the  cases $p=1$ and $p=\infty$.
\end{abstract}
\noindent\emph{Keywords.} Harmonic function; Poisson integral; Khavinson problem;
sharp gradient estimate; harmonic Hardy space; convexity.\\
\emph{2020 Mathematics Subject Classification.} Primary 31B05; Secondary 31B10, 42B30, 26D15.

\section{Introduction and main results}\label{sec:intro}
Let $\B^n=\{x\in\R^n:|x|<1\}$, $n\ge3$, and let $\sigma$ be
surface measure on $\Sph^{n-1}=\partial\B^n$, normalized by
$\sigma(\Sph^{n-1})=1$. Throughout the paper,
\[
 1<p<\infty,\qquad q=\frac{p}{p-1}\in(1,\infty),
 \qquad \frac1p+\frac1q=1.
\]
All boundary functions are real-valued, and all boundary norms use
$\sigma$.  For $f\in L^p(\Sph^{n-1},\sigma)$, define
\begin{equation}\label{eq:poisson}
 P[f](x)=\int_{\Sph^{n-1}}P(x,\zeta)f(\zeta)\dd\sigma(\zeta),
 \qquad P(x,\zeta)=\frac{1-|x|^2}{|x-\zeta|^n}.
\end{equation}
This is the classical Poisson integral; its basic harmonicity and
normalization are recalled in \cite[Chapter 1]{ABR}.
For a unit vector $\ell\in\R^n$, write
$D_\ell U=\nabla U\cdot\ell$ and put
\begin{equation}\label{eq:norm-definitions}
 c_{n,p}(x;\ell)=\sup_{\|f\|_p\le1}|D_\ell P[f](x)|,
 \qquad c_{n,p}(x)=\sup_{\|f\|_p\le1}|\nabla P[f](x)|.
\end{equation}
Thus $c_{n,p}(x;\ell)$ and $c_{n,p}(x)$ are the best constants in
the pointwise estimates of the directional derivative and of the
gradient of $P[f]$ at $x$ in terms of $\|f\|_p$.  Since
$|b|=\sup_{|\ell|=1}|b\cdot\ell|$ for $b\in\R^n$, interchanging the
suprema over $f$ and $\ell$ gives
\[
 c_{n,p}(x)=\sup_{|\ell|=1}c_{n,p}(x;\ell).
\] The \emph{Khavinson
problem} asks in which direction $\ell$ the constant
$c_{n,p}(x;\ell)$ is largest. The natural candidate is the radial
direction, and the question is whether
\begin{equation}\label{eq:khavinson-question}
 c_{n,p}(x)=c_{n,p}\bigl(x;x/|x|\bigr)\qquad(x\ne0).
\end{equation}

The problem goes back to Khavinson \cite{Khavinson}, who found the
best constant for the radial derivative of a bounded harmonic function
in $\B^3$ and conjectured that the same constant governs the gradient.
Kresin and Maz'ya \cite{KresinMazyaBall,KresinMazyaBook} extended the
question to boundary functions in $L^p$, $1\le p\le\infty$, and proved
\eqref{eq:khavinson-question} in the ball for $p=1$ and $p=2$; in the
half-space they proved its analogue for $p=1,2,\infty$
\cite{KresinMazyaHalf}. Earlier sharp estimates of this kind, and
their origins in complex analysis, are discussed in
\cite{MacintyreRogosinski,ProtterWeinberger,KresinMazyaLNM}. The case
$p=\infty$ in the ball, known as the Khavinson conjecture, resisted
for some time: Markovi\'c \cite{Markovic} proved it near the boundary,
Kalaj \cite{Kalaj} in dimension four, Melentijevi\'c
\cite{Melentijevic} in dimension three, and finally Liu \cite{Liu} in
all dimensions, by means of Gegenbauer-polynomial identities. Liu's
theorem yields a Schwarz--Pick lemma for harmonic functions
\cite{LiuSP,KhalfallahMateljevicPurtic}; for related Schwarz-type
lemmas and sharp estimates in harmonic Hardy spaces we refer to
\cite{Burgeth,Colonna,KalajMarkovicBall,KalajVuorinen,Mateljevic2018}.
In the plane the
classification of extremal directions is different
\cite{KalajMarkovicDisk}. For hyperbolic harmonic functions in the
ball the problem was studied in
\cite{KhalfallahHagguiMateljevic,ChenKalajMelentijevic,ChenKalaj};
there, for boundary functions in $L^p$ with conjugate exponent
$q\in(1,n/(n-1))$, the
tangential directions are the extremal ones
\cite{ChenKalajMelentijevic}. For Euclidean harmonic functions in
$\B^n$, $n\ge3$,  we solve the corresponding sharp directional problem
for all $1<p<\infty$ (for $p=2$ this recovers the result of Kresin and
Maz'ya): the radial
direction is extremal for every $p$, and the directional constants
are strictly ordered.

\begin{theorem}\label{thm:main}
Let $n\ge3$ and $1<p<\infty$. At $x\in\B^n\setminus\{0\}$, put
$n_x=x/|x|$. The constant $c_{n,p}(x;\ell)$ depends only on
$|x|$ and $|\ell\cdot n_x|$, and
\begin{equation}\label{eq:ordering}
 |\ell_1\cdot n_x|<|\ell_2\cdot n_x|
 \quad\Longrightarrow\quad
 c_{n,p}(x;\ell_1)<c_{n,p}(x;\ell_2).
\end{equation}
Thus the radial directions $\pm n_x$ are exactly the maximizing directions,
and the directions perpendicular to $x$ are exactly the minimizing ones.
In particular,
\[
 c_{n,p}(x)=c_{n,p}(x;n_x).
\]
For $r=|x|$, set
\begin{equation}\label{eq:parameters}
 a=\frac{n-2}{n}r,\qquad \nu=\frac{nq}{2}-n+1.
\end{equation}
Then
\begin{equation}\label{eq:norm}
\begin{split}
 c_{n,p}(x)={}&n(1-r^2)^{-n+(n-1)/q}\\
 &\times\left[
 \frac{\Gamma(n/2)}{\sqrt\pi\,\Gamma((n-1)/2)}
 \int_{-1}^{1}|s-a|^q(1+r^2-2rs)^\nu
               (1-s^2)^{(n-3)/2}\dd s\right]^{1/q}.
\end{split}
\end{equation}
At the centre, every direction has the same norm, namely
\begin{equation}\label{eq:center}
 c_{n,p}(0)=n\left[
 \frac{\Gamma(n/2)\Gamma((q+1)/2)}
 {\sqrt\pi\,\Gamma((n+q)/2)}\right]^{1/q}.
\end{equation}
\end{theorem}

The functions for which the estimates are attained can be
described explicitly.

\begin{proposition}\label{prop:equality}
Fix $x\in\B^n$ and a unit vector $\ell$, and let
$K(\zeta)=D_\ell P(x,\zeta)$. The unique real function $f$ with $\|f\|_p=1$ and
$D_\ell P[f](x)=c_{n,p}(x;\ell)$ is
\begin{equation}\label{eq:extremizer}
 f(\zeta)=\frac{\sgn K(\zeta)|K(\zeta)|^{q-1}}
                    {\|K\|_q^{q-1}}
 \quad\text{almost everywhere}.
\end{equation}
The value $-c_{n,p}(x;\ell)$ is attained only by $-f$. If
$x\ne0$, a function of norm one satisfies
$|\nabla P[f](x)|=c_{n,p}(x)$ if and only if it is one of the two
functions $\pm f$ corresponding to $\ell=n_x$.
\end{proposition}

These results can be restated in terms of the harmonic Hardy
space $h^p(\B^n)$, which consists of the harmonic functions $U$ on
$\B^n$ with
\[
 \|U\|_{h^p}=\sup_{0<\rho<1}
 \Bigl(\int_{\Sph^{n-1}}|U(\rho\zeta)|^p\dd\sigma(\zeta)\Bigr)^{1/p}
 <\infty .
\]
For $1<p<\infty$ the map $f\mapsto P[f]$ is an isometry of
$L^p(\Sph^{n-1})$ onto $h^p(\B^n)$ \cite[Theorem~6.13]{ABR}, and we
obtain the following.

\begin{corollary}\label{cor:hardy}
Let $n\ge3$, $1<p<\infty$, and let $U\in h^p(\B^n)$ be real-valued.
Then
\begin{equation}\label{eq:hardy}
 |\nabla U(x)|\le c_{n,p}(x)\,\|U\|_{h^p}\qquad(x\in\B^n),
\end{equation}
where $c_{n,p}(x)$ is given by \eqref{eq:norm} and \eqref{eq:center}.
The constant is sharp at every point, and it is also the sharp
constant in the estimate of the radial derivative alone. For $x\ne0$
and $U\not\equiv0$, equality holds in \eqref{eq:hardy} if and only if
$U=\lambda P[f]$, where $\lambda\in\R\setminus\{0\}$ and $f$ is the
function \eqref{eq:extremizer} with $\ell=n_x$.
\end{corollary}

Our method requires $1<p<\infty$, but its conclusion survives at $p\in \{1,\infty\}$ by a limiting argument. For $p=\infty$ and $p=1$ we define
$c_{n,p}(x;\ell)$ and $c_{n,p}(x)$ by \eqref{eq:norm-definitions},
with $f\in L^\infty(\Sph^{n-1})$ and $f\in L^1(\Sph^{n-1})$
respectively.

\begin{corollary}\label{cor:endpoints}
Let $n\ge3$, $p\in\{1,\infty\}$ and $x\in\B^n\setminus\{0\}$. Then
\[
 |\ell_1\cdot n_x|\le|\ell_2\cdot n_x|
 \quad\Longrightarrow\quad
 c_{n,p}(x;\ell_1)\le c_{n,p}(x;\ell_2),
\]
and consequently $c_{n,p}(x)=c_{n,p}(x;n_x)$. Moreover,
$c_{n,\infty}(x)$ is given by the right-hand side of \eqref{eq:norm}
with $q=1$, and
\[
 c_{n,1}(x)=\frac{n+(n-2)r}{(1-r)^n},\qquad r=|x|.
\]
\end{corollary}

For $p=\infty$ the equality $c_{n,\infty}(x)=c_{n,\infty}(x;n_x)$ is
Liu's theorem \cite{Liu}, and for $p=1$ it is due to Kresin and Maz'ya
\cite{KresinMazyaBall}; Corollary~\ref{cor:endpoints} thus gives a new
proof of both.

The convexity statement underlying the proof is also a main result.
Fix $0<r<1$ and $q>1$,
retain $a,\nu$ from \eqref{eq:parameters}, and put
\begin{equation}\label{eq:Delta}
 \Delta_r(s)=1+r^2-2rs,\qquad -1\le s\le1.
\end{equation}
Let $\D=\{z\in\C:|z|<1\}$, write $z=s+it$, and use ordinary area
measure $\dd A(z)=\dd s\dd t$. Define
\begin{equation}\label{eq:Kq}
 K_q(z)=\frac{n-2}{2\pi}
 (1-|z|^2)^{(n-4)/2}\Delta_r(s)^\nu
\end{equation}
and
\begin{equation}\label{eq:Fq}
 \begin{aligned}
 \gamma_c(z)&=c(s-a)+\sqrt{1-c^2}\,t,\\
 F_q(c)&=\int_\D|\gamma_c(z)|^qK_q(z)\dd A(z),
 \qquad -1\le c\le1.
 \end{aligned}
\end{equation}
The factor $\Delta_r(s)^\nu$ is bounded above and below by positive
constants for fixed $r,q$. The disc weight has exponent
$(n-4)/2>-1$, so $K_q\in L^1(\D)$ and the displayed integral is finite.

\begin{theorem}\label{thm:convexity}
Let $n\ge3$, $0<r<1$ and $1<q<\infty$. The function $F_q$ defined in
\eqref{eq:Fq} is continuous and even on $[-1,1]$, twice continuously
differentiable on $(-1,1)$, and satisfies $F_q''(c)>0$ for $-1<c<1$.
\end{theorem}

By duality, $c_{n,p}(x;\ell)$ is the $L^q$ norm of the differentiated
Poisson kernel. A boundary M\"obius substitution and spherical slicing
express its $q$th power as a positive constant multiple of $F_q(c)$,
where $c=|\ell\cdot n_x|$. Since $F_q$ is even, its strict convexity
implies the required strict directional ordering. Liu \cite{Liu}
obtained the corresponding convexity at $q=1$ using Gegenbauer
expansions. 

Section~\ref{sec:preliminaries} contains the reduction to the disc.
Section~\ref{sec:smooth} introduces and validates the rotated coordinates
and establishes the curvature formula for a general $C^2$ function.
Section~\ref{sec:proof} applies it to the absolute power and completes the main results.

\section{Preliminary results}\label{sec:preliminaries}
\subsection{Reduction to the disc}\label{sec:reduction}
Differentiation of \eqref{eq:poisson} along a unit vector $\ell$ gives 
\[
 D_\ell P[f](x)=\int_{\Sph^{n-1}}D_\ell P(x,\zeta)f(\zeta)\dd\sigma(\zeta).
\]
H\"older's inequality and its equality function give
\begin{equation}\label{eq:duality}
 c_{n,p}(x;\ell)=\|D_\ell P(x,\cdot)\|_q,
 \qquad c_{n,p}(x)=\max_{|\ell|=1}c_{n,p}(x;\ell).
\end{equation}
For the second identity, write $|b|=\sup_{|\ell|=1}|b\cdot\ell|$ for $b\in\R^n$ and
interchange the suprema over $f$ and $\ell$; the supremum over
$\ell$ is attained because $\ell\mapsto c_{n,p}(x;\ell)$ is continuous
on the unit sphere.

To compute the norm in \eqref{eq:duality} we change variables on the
sphere by a M\"obius substitution, see for instance  \cite[Section~2]{KalajMarkovicBall} and  \cite[Section~2.1]{Stoll}.

\begin{lemma}\label{lem:mobius}
For $x\in\B^n$ and $|\eta|=1$, put
\[
 \tau_x(\eta)=x+\frac{1-|x|^2}{|x-\eta|^2}(x-\eta).
\]
This map is a smooth involution of $\Sph^{n-1}$, and under
$\zeta=\tau_x(\eta)$ the standard identities
\begin{equation}\label{eq:mobius}
 |x-\zeta|^2=\frac{(1-|x|^2)^2}{|x-\eta|^2},\qquad
 \dd\sigma(\zeta)=
 \left(\frac{1-|x|^2}{|x-\eta|^2}\right)^{n-1}\dd\sigma(\eta)
\end{equation}
hold. Moreover,
\begin{equation}\label{eq:transformed-gradient}
 \left.\nabla_xP(x,\zeta)\right|_{\zeta=\tau_x(\eta)}
 =-\frac{n|x-\eta|^n}{(1-|x|^2)^n}
       \left(\eta-\frac{n-2}{n}x\right).
\end{equation}

\end{lemma}

We next normalize the point and the direction. If $\mathcal O$ is an orthogonal map, then
$P(\mathcal O x,\mathcal O\zeta)=P(x,\zeta)$ and $\sigma$ is invariant
under $\mathcal O$, so that
$c_{n,p}(\mathcal O x;\mathcal O\ell)=c_{n,p}(x;\ell)$. We may therefore
rotate $x$ to $re_1$, and then, by a rotation fixing $e_1$, bring the
component of $\ell$ orthogonal to $e_1$ to a nonnegative multiple of
$e_2$. Since $\ell$ and $-\ell$ give the same constant, it suffices to consider
\[
 x=re_1,\quad 0<r<1,\qquad
 \ell_c=ce_1+\sqrt{1-c^2}\,e_2,\quad 0\le c\le1.
\]
In particular, $c_{n,p}(x;\ell)$ depends only on $r=|x|$ and
$c=|\ell\cdot n_x|$. It will be convenient to allow $-1\le c\le1$.

With $a,\nu$ and $\Delta_r$ as in
\eqref{eq:parameters} and \eqref{eq:Delta}, we have
$(1-r)^2\le\Delta_r(s)\le(1+r)^2$ and
$|re_1-\eta|^2=\Delta_r(\eta_1)$ for $\eta\in\Sph^{n-1}$. By
\eqref{eq:duality}, \eqref{eq:mobius} and
\eqref{eq:transformed-gradient},
\begin{equation}\label{eq:reduction-sphere}
\begin{split}
 c_{n,p}(re_1;\ell_c)^q
 ={}&n^q(1-r^2)^{n-1-nq}\\
 &\times\int_{\Sph^{n-1}}
 |c(\eta_1-a)+\sqrt{1-c^2}\,\eta_2|^q
 \Delta_r(\eta_1)^\nu\dd\sigma(\eta).
\end{split}
\end{equation}

The integrand in \eqref{eq:reduction-sphere} depends only on
$(\eta_1,\eta_2)$. Such integrals reduce to integrals over the unit
disc $\D=\{z\in\C:|z|<1\}$ by the following special case of the slice
integration formula on spheres \cite[Theorem~A.4]{ABR}; in this form
it is stated in \cite[Corollary B]{KhalfallahHagguiMateljevic}.

\begin{lemma}\label{lem:slicing}
Let $n\ge3$ and let $g$ be a Borel function on  the unit disc $\D$
such that $\eta\mapsto g(\eta_1+i\eta_2)$ is $\sigma$-integrable. Then
\begin{equation}\label{eq:slicing}
 \int_{\Sph^{n-1}}g(\eta_1+i\eta_2)\dd\sigma(\eta)
 =\frac{n-2}{2\pi}\int_\D
       g(z)(1-|z|^2)^{(n-4)/2}\dd A(z),
\end{equation}
where $\dd A(z)=\dd s\dd t$ is ordinary area measure.
\end{lemma}

With $K_q$, $\gamma_c$ and $F_q$ as defined in
\eqref{eq:Kq}--\eqref{eq:Fq}, the slicing formula applies to the
integral in \eqref{eq:reduction-sphere}.
Then \eqref{eq:reduction-sphere} becomes
\begin{equation}\label{eq:c-reduction}
 c_{n,p}(re_1;\ell_c)
 =n(1-r^2)^{-n+(n-1)/q}F_q(c)^{1/q},
\end{equation}
where $F_q(c)$ is given by \eqref{eq:Fq}.
The bound $|\gamma_c(z)|\le1+a$ and integrability of $K_q$ prove continuity
of $F_q$ on $[-1,1]$ by dominated convergence. Also, for $z=s+it$, we have
\[
 \gamma_{-c}(\overline{z})=-\gamma_c(z),\qquad K_q(\overline{z})=K_q(z),
\]
so $F_q(-c)=F_q(c)$. Since the factor in front of $F_q(c)^{1/q}$
in \eqref{eq:c-reduction} does not depend on $c$, the ordering
\eqref{eq:ordering} is equivalent to the strict monotonicity of $F_q$
on $[0,1]$. This follows from Theorem~\ref{thm:convexity}, stated in
Section~\ref{sec:intro} and proved in Sections~\ref{sec:smooth} and~\ref{sec:proof}.

\section{The second derivative of \texorpdfstring{$F_q$}{Fq}}\label{sec:smooth}
 Note that for $q\ge2$ the function $\tau\mapsto|\tau|^q$ is twice continuously
differentiable, whereas for $1<q<2$ its second derivative is singular at zero;
in that case we shall approximate it by smooth functions in Section~\ref{sec:proof}.
We first prove the required integral identities for an arbitrary
$\Phi\in C^2(\R)$, defining
\begin{equation}\label{eq:test-definition}
 F_{q,\Phi}(c)=\int_\D\Phi(\gamma_c(z))K_q(z)\dd A(z).
\end{equation}
  Let
\[
 \alpha\in[0,\pi],\qquad c=\cos\alpha,\qquad
 \sin\alpha=\sqrt{1-c^2}.
\]
Thus $c+i\sin\alpha=e^{i\alpha}$. For $z=s+it$, set
\begin{equation}\label{eq:chord-coordinates}
 \xi=e^{-i\alpha}z=u+iv,\qquad z=e^{i\alpha}(u+iv).
\end{equation}
Hence
\begin{equation}\label{eq:rotation-measure}
 |z|^2=u^2+v^2=|\xi|^2,\qquad
 \dd A(z)=\dd u\dd v=\dd A(\xi),
\end{equation}
and the unit disc is mapped onto itself.
Explicitly,
\begin{equation}\label{eq:coordinate-components}
 \begin{aligned}
 u&=cs+t\sin\alpha,&v&=-s\sin\alpha+ct,\\
 s&=cu-v\sin\alpha,&t&=u\sin\alpha+cv.
 \end{aligned}
\end{equation}
  In these coordinates,
\begin{equation}\label{eq:affine-rotated}
 \gamma_c\bigl(s+it\bigr)
 =(cs+t\sin\alpha)-ac =u-ac.
\end{equation}
In  particular,
 \[ |\gamma_c(z)|\leq 1+a.\]
 A derivative with
respect to $c$ in \eqref{eq:test-definition} keeps the point
$z=s+it$ fixed. Since
\[
 \frac{\dd}{\dd c}\sin\alpha=-\frac{c}{\sin\alpha},\qquad
 \frac{\dd}{\dd c}\left(\frac{c}{\sin\alpha}\right)=\frac1{\sin^3\alpha},
\]
we obtain
\begin{equation}\label{eq:parameter-derivatives}
 \partial_c\gamma_c(z)=s-a-\frac{c}{\sin\alpha}\, t,
 \qquad \partial_{cc}\gamma_c(z)=-\frac{t}{\sin^3\alpha}.
\end{equation}
 In the rotated coordinates, by \eqref{eq:coordinate-components},
 \begin{equation}\label{eq:parameter-derivative-rotated}
  \partial_c\gamma_c(z)=-a-\frac{v}{\sin\alpha}.
 \end{equation}
Direct differentiation of \eqref{eq:test-definition} twice would give
\[
 F_{q,\Phi}''(c)=
 \int_\D\Phi''(\gamma_c)(\partial_c\gamma_c)^2K_q\dd A
 -\int_\D\Phi'(\gamma_c)\frac{t}{\sin^3\alpha}K_q\dd A.
\]
Even if $\Phi$ is convex, the second term has no definite sign. The
following two identities remove this term after integration. For $z=s+it\in \D$, define

\begin{align}
 H_q(z)&=(1-|z|^2)K_q(z),\label{eq:H-B}\\
 B_q(z)&=a+\frac{2r\nu}{n-2}\frac{1-|z|^2}{\Delta_r(s)},\label{eq:B}\\
 T_q(z)&=\frac{H_q(z)}{n-2} \left(a+\frac{2r\nu}{n}\frac{1-|z|^2}{\Delta_r(s)} \right),
 \label{eq:Tq}\\
 E_q(z)&=B_q(z)^2-
 \frac{4r^2\nu(q-1)}{(n-2)^2}
 \left(\frac{1-|z|^2}{\Delta_r(s)}\right)^2.
 \label{eq:Eq}
\end{align}
All four are functions of  $z$, independent of $c$. The coefficient in $T_q$ is
chosen so that the $v$-terms cancel in the proof of \eqref{eq:weighted-second} below.

\begin{lemma}\label{lem:weighted}
Let $0<\alpha<\pi$,  $c=\cos\alpha$, and
$z=e^{i\alpha}(u+iv)\in\D$.  For a function $G$ on $\D$, write
$\partial_vG(z)$ for the derivative of $v\mapsto G(e^{i\alpha}(u+iv))$ with
$\alpha,u$ fixed. Then
\begin{align}
 \sin\alpha\,(\partial_c\gamma_c)(z)K_q(z)
 &=-\sin\alpha\,B_q(z)K_q(z)
   +\frac{1}{n-2}\partial_vH_q(z),
 \label{eq:weighted-first}\\
 \sin\alpha\,(\partial_c\gamma_c)(z)B_q(z)K_q(z)
 &=-\sin\alpha\,E_q(z)K_q(z)
   +\partial_vT_q(z).
 \label{eq:weighted-second}
\end{align}
Moreover,  $\partial_vH_q$ and $\partial_vT_q$ belong to $L^1(\D)$.
\end{lemma}

\begin{proof}
In the rotated coordinates  (see \eqref{eq:coordinate-components}), $s=u\cos\alpha-v\sin\alpha$ and
$|z|^2=u^2+v^2$. With $u,\alpha$ fixed, we consequently have
\begin{equation}\label{eq:transverse-elementary}
 \partial_v s=-\sin\alpha,\qquad
 \partial_v(1-|z|^2)=-2v,\qquad
 \partial_v\Delta_r(s)=2r\sin\alpha.
\end{equation}
Writing $H_q(z)=\frac{n-2}{2\pi}(1-|z|^2)^{(n-2)/2}\Delta_r(s)^\nu$,
the product rule and \eqref{eq:transverse-elementary} give
\[
 \partial_v H_q(z)
 =\frac{n-2}{2\pi}\bigl[-(n-2)v(1-|z|^2)^{(n-4)/2}\Delta_r(s)^\nu
  +2r\nu\sin\alpha\,(1-|z|^2)^{(n-2)/2}\Delta_r(s)^{\nu-1}\bigr].
\]
Dividing by $(n-2)K_q(z)>0$ and using \eqref{eq:B}, we obtain
\begin{equation}\label{eq:H-v-expanded}
 \frac{\partial_v H_q(z)}{(n-2)K_q(z)}
 =-v+\frac{2r\nu\sin\alpha}{n-2}\frac{1-|z|^2}{\Delta_r(s)}
 =-v+\sin\alpha\,\bigl(B_q(z)-a\bigr).
\end{equation}
By \eqref{eq:parameter-derivative-rotated}, we have
$\sin\alpha\,(\partial_c\gamma_c)(z)=-a\sin\alpha-v$, which, together with
\eqref{eq:H-v-expanded}, yields \eqref{eq:weighted-first}.

For \eqref{eq:weighted-second}, note from \eqref{eq:B} and \eqref{eq:Tq} that
\[
 T_q(z)=\frac{H_q(z)}{n-2}\left[B_q(z)-\frac{2}{n}\bigl(B_q(z)-a\bigr)\right].
\]
Applying the product rule to $T_q(z)$ and substituting $\frac{\partial_v H_q(z)}{(n-2)K_q(z)}
=\sin\alpha\,\bigl[(\partial_c\gamma_c)(z)+B_q(z)\bigr]$ from \eqref{eq:weighted-first}
together with $H_q(z)=(1-|z|^2)K_q(z)$ gives
\begin{equation}\label{eq:Tq-product}
 \begin{split}
 \frac{\partial_v T_q(z)}{K_q(z)}
 ={}&\sin\alpha\,(\partial_c\gamma_c)(z)B_q(z)+\sin\alpha\,B_q(z)^2\\
 &-\frac{2}{n}\bigl(B_q(z)-a\bigr)\sin\alpha\,\bigl[(\partial_c\gamma_c)(z)+B_q(z)\bigr]
  +\frac{1-|z|^2}{n}\,\partial_v B_q(z).
 \end{split}
\end{equation}
By the quotient rule and \eqref{eq:transverse-elementary},
\[
 (1-|z|^2)\,\partial_v\left[\frac{1-|z|^2}{\Delta_r(s)}\right]
 =-2\,\frac{1-|z|^2}{\Delta_r(s)}
   \left(v+r\sin\alpha\,\frac{1-|z|^2}{\Delta_r(s)}\right),
\]
so multiplying by $\frac{2r\nu}{n(n-2)}$ and using \eqref{eq:B} gives
\[
 \frac{1-|z|^2}{n}\,\partial_v B_q(z)
 =-\frac{2}{n}\bigl(B_q(z)-a\bigr)
   \left(v+r\sin\alpha\,\frac{1-|z|^2}{\Delta_r(s)}\right).
\]
In \eqref{eq:Tq-product}, substitute $\sin\alpha\,\bigl[(\partial_c\gamma_c)(z)+B_q(z)\bigr]
=-v+\sin\alpha\,\bigl(B_q(z)-a\bigr)$ from \eqref{eq:H-v-expanded}. The $-v$ and $+v$
terms inside the cofactor of $-\frac{2}{n}\bigl(B_q(z)-a\bigr)$ cancel, leaving
\[
 \frac{\partial_v T_q(z)}{K_q(z)}
 -\sin\alpha\,(\partial_c\gamma_c)(z)B_q(z)
 =\sin\alpha\,B_q(z)^2
  -\frac{2}{n}\bigl(B_q(z)-a\bigr)\sin\alpha
   \left[B_q(z)-a+r\,\frac{1-|z|^2}{\Delta_r(s)}\right].
\]
Substituting $B_q(z)-a=\frac{2r\nu}{n-2}\frac{1-|z|^2}{\Delta_r(s)}$ and using
$2\nu+n-2=n(q-1)$ (from $\nu=nq/2-n+1$), the last term becomes
\[
 -\sin\alpha\,\frac{4r^2\nu(2\nu+n-2)}{n(n-2)^2}
  \left(\frac{1-|z|^2}{\Delta_r(s)}\right)^2
 =-\sin\alpha\,\frac{4r^2\nu(q-1)}{(n-2)^2}
  \left(\frac{1-|z|^2}{\Delta_r(s)}\right)^2.
\]
Comparing with the definition \eqref{eq:Eq} of $E_q(z)$ immediately gives
\eqref{eq:weighted-second}.

 Finally, for fixed $\alpha$ the functions $\partial_c\gamma_c$,
$B_q$ and $E_q$ are bounded on $\D$, so by \eqref{eq:weighted-first} and
\eqref{eq:weighted-second} both $|\partial_vH_q|$ and $|\partial_vT_q|$ are
bounded by a constant multiple of $K_q\in L^1(\D)$.
\end{proof}

\begin{lemma}\label{lem:chord-zero}
Fix $0<\alpha<\pi$, put $c=\cos\alpha$, and let $\Theta$ be a bounded
Borel function on $[-1-a,1+a]$. For either $G=H_q$ or $G=T_q$,
\begin{equation}\label{eq:tangential-zero}
 \int_{u^2+v^2<1}\Theta(u-ac)
 \partial_v\bigl[G(e^{i\alpha}(u+iv))\bigr]\dd u\dd v=0.
\end{equation}
\end{lemma}
\begin{proof}
Fix $u\in(-1,1)$. On the interval
$[-\sqrt{1-u^2},\sqrt{1-u^2}]$, the function
$v\mapsto G(e^{i\alpha}(u+iv))$ is the product of
$(1-u^2-v^2)^{(n-2)/2}$ and a function smooth on the closed interval.
It is continuous, vanishes at both endpoints, and its derivative on
the interior is integrable up to the endpoints. Therefore
\begin{align*}
 &\int_{-\sqrt{1-u^2}}^{\sqrt{1-u^2}}
 \Theta(u-ac)\partial_v[G(e^{i\alpha}(u+iv))]\dd v\\
 &\qquad=\Theta(u-ac)
 \left[G(e^{i\alpha}(u+iv))\right]_{v=-\sqrt{1-u^2}}^{v=\sqrt{1-u^2}}
 =0.
\end{align*}
The double integral is absolutely convergent by the boundedness of
$\Theta$ and Lemma~\ref{lem:weighted}. Fubini's theorem gives \eqref{eq:tangential-zero}.
In particular, the proof applies to $\Theta=\Phi'$ and $\Theta=\Phi''$.
\end{proof}

\begin{lemma}\label{lem:smooth}
Let $\Phi\in C^2(\R)$. Then $F_{q,\Phi}\in C^2(-1,1)$, and
\begin{align}
 F_{q,\Phi}'(c)&=-\int_\D\Phi'(\gamma_c(z))B_q(z)K_q(z)\dd A(z),
 \label{eq:smooth-first}\\
 F_{q,\Phi}''(c)&=\int_\D\Phi''(\gamma_c(z))E_q(z)K_q(z)\dd A(z).
 \label{eq:smooth-second}
\end{align}
\end{lemma}

\begin{proof}[Proof of Lemma~\ref{lem:smooth}]
On each compact subinterval of $(-1,1)$, the function $\partial_c\gamma_c$
is uniformly bounded on $\overline{\D}$, while $\Phi,\Phi',\Phi''$ are
bounded on $[-1-a,1+a]$ and $B_q,E_q$ are bounded on $\overline{\D}$.
Every integrand obtained by parameter differentiation is consequently
dominated by a constant multiple of $K_q\in L^1(\D)$. Differentiation under
the integral sign and continuity of the resulting derivatives on $(-1,1)$
therefore follow from dominated convergence.

Fix $c\in(-1,1)$ and set $\alpha=\arccos c\in(0,\pi)$, so $\sin\alpha>0$.
In the rotated coordinates $z=e^{i\alpha}(u+iv)$, we have $\gamma_c(z)=u-ac$,
which is independent of $v$. Consequently, for any $\Theta\in C(\R)$ and either primitive $G=\frac{1}{n-2}H_q$ or $G=T_q$, Lemma~\ref{lem:chord-zero} gives
\[
 \int_{u^2+v^2<1}\Theta(u-ac)\,\partial_v\bigl[G(e^{i\alpha}(u+iv))\bigr]\dd u\dd v=0.
\]

Multiplying \eqref{eq:weighted-first} and \eqref{eq:weighted-second} by
$\Theta(\gamma_c(z))$, integrating over $\D$, and dividing by $\sin\alpha>0$
therefore yields
\begin{align*}
 \int_\D\Theta(\gamma_c(z))(\partial_c\gamma_c)(z)K_q(z)\dd A(z)
 &=-\int_\D\Theta(\gamma_c(z))B_q(z)K_q(z)\dd A(z),\\
 \int_\D\Theta(\gamma_c(z))(\partial_c\gamma_c)(z)B_q(z)K_q(z)\dd A(z)
 &=-\int_\D\Theta(\gamma_c(z))E_q(z)K_q(z)\dd A(z).
\end{align*}
Differentiating $F_{q,\Phi}(c)$ under the integral sign and applying the first
identity with $\Theta=\Phi'$ gives \eqref{eq:smooth-first}. Since $B_q(z)$ and
$K_q(z)$ are independent of $c$, differentiating \eqref{eq:smooth-first} under
the integral sign and applying the second identity with $\Theta=\Phi''$ gives
\eqref{eq:smooth-second}.
\end{proof}

\section{Proofs of the main results}\label{sec:proof}

We now return to the function $\Phi(\tau)=|\tau|^q$, for which
$F_{q,\Phi}=F_q$.

\begin{proposition}\label{prop:curvature}
Let $n\ge3$, $0<r<1$ and $q>1$. Then $F_q\in C^2(-1,1)$ and
\begin{equation}\label{eq:bulk-curvature}
 F_q''(c)=q(q-1)\int_\D
       |\gamma_c(z)|^{q-2}E_q(z)K_q(z)\dd A(z),\qquad -1<c<1,
\end{equation}
where the integral converges absolutely. For $q=2$ the factor
$|\gamma_c|^{q-2}$ is understood to be $1$.
\end{proposition}

\begin{proof}
For $q\ge2$, the function $\Phi(\tau)=|\tau|^q$ belongs to $C^2(\R)$ with
\[
 \Phi'(\tau)=q\sgn(\tau)|\tau|^{q-1},\qquad
 \Phi''(\tau)=q(q-1)|\tau|^{q-2}
\]
(where $\Phi''(0)=0$ for $q>2$ and $\Phi''\equiv2$ for $q=2$). Since the
resulting integrand is dominated by a constant multiple of $K_q$,
Lemma~\ref{lem:smooth} yields the claim directly.

Suppose now that $1<q<2$. Since $|\tau|^q$ is only $C^1(\R)$, we regularize it by setting
\begin{equation}\label{eq:phi-eps}
 \Phi_\varepsilon(\tau)=(\tau^2+\varepsilon^2)^{q/2}\qquad(\varepsilon>0).
\end{equation}
Differentiation with respect to $\tau$ gives
\begin{align}
 \Phi_\varepsilon'(\tau)
 &=q\tau(\tau^2+\varepsilon^2)^{q/2-1},\label{eq:phi-first}\\
 \Phi_\varepsilon''(\tau)
 &=q(\tau^2+\varepsilon^2)^{q/2-2}
                   \bigl[\varepsilon^2+(q-1)\tau^2\bigr].\label{eq:phi-second}
\end{align}
Since $0<q-1<1$ and $q-2<0$, for $\tau\ne0$ we have
\begin{equation}\label{eq:regularization-bound}
 0<\Phi_\varepsilon''(\tau)
 \le q(\tau^2+\varepsilon^2)^{(q-2)/2}
 \le q|\tau|^{q-2},\qquad
 \lim_{\varepsilon\downarrow0}\Phi_\varepsilon''(\tau)=q(q-1)|\tau|^{q-2}.
\end{equation}
Moreover, subadditivity of $b\mapsto b^{q/2}$ on $[0,\infty)$ gives
\begin{equation}\label{eq:phi-uniform}
 0\le\Phi_\varepsilon(\tau)-|\tau|^q\le\varepsilon^q\qquad(\tau\in\R),
\end{equation}
while for the first derivatives,
\begin{equation}\label{eq:phi-prime-uniform}
 \left|\Phi_\varepsilon'(\tau)
       -q\sgn(\tau)|\tau|^{q-1}\right|
 \le q\varepsilon^{q-1}\qquad(\tau\in\R).
\end{equation}
Indeed, both derivatives share the sign of $\tau$ with
$|\Phi_\varepsilon'(\tau)|\le q|\tau|^{q-1}$, which gives
\eqref{eq:phi-prime-uniform} for $|\tau|\le\varepsilon$. For
$|\tau|\ge\varepsilon$, applying $1-(1+b)^{-(2-q)/2}\le\frac{2-q}{2}b\le b$
with $b=\varepsilon^2/\tau^2$ yields
\[
 q|\tau|^{q-1}\bigl[1-(1+\varepsilon^2/\tau^2)^{(q-2)/2}\bigr]
 \le q\varepsilon^2|\tau|^{q-3}\le q\varepsilon^{q-1}.
\]

Let $F_{q,\varepsilon}=F_{q,\Phi_\varepsilon}$. By Lemma~\ref{lem:smooth},
\begin{align}
 F_{q,\varepsilon}'(c)
 &=-\int_\D\Phi_\varepsilon'(\gamma_c)B_qK_q\dd A,
 \label{eq:regularized-first}\\
 F_{q,\varepsilon}''(c)
 &=\int_\D\Phi_\varepsilon''(\gamma_c)E_qK_q\dd A.
 \label{eq:regularized-second}
\end{align}
By \eqref{eq:phi-uniform}--\eqref{eq:phi-prime-uniform}, the boundedness of
$B_q$, and $K_q\in L^1(\D)$, we obtain
\begin{equation}\label{eq:limit-first}
 \begin{gathered}
 F_{q,\varepsilon}\longrightarrow F_q,\qquad
 F_{q,\varepsilon}'\longrightarrow G_q\quad
 \text{uniformly on }(-1,1),\\
 G_q(c)=-q\int_\D\sgn(\gamma_c)|\gamma_c|^{q-1}B_qK_q\dd A.
 \end{gathered}
\end{equation}
In particular, $G_q$ is continuous on $(-1,1)$.

For the second derivatives, boundedness of $E_q$ and $\Delta_r(s)^\nu$ on
$\overline{\D}$ yields a constant $m=m(n,r,q)<\infty$ such that
\begin{equation}\label{eq:weight-majorant}
 |E_q(z)|K_q(z)\le m(1-|z|^2)^{(n-4)/2}\qquad(z\in\D).
\end{equation}
Fix $c\in(-1,1)$, set $\alpha=\arccos c$, and write $z=e^{i\alpha}(u+iv)$, so
$\gamma_c(z)=u-ac$. Define
\[
 A_c(u)=\int_{-\sqrt{1-u^2}}^{\sqrt{1-u^2}}
 (E_qK_q)\bigl(e^{i\alpha}(u+iv)\bigr)\dd v\qquad(|u|<1),
\]
and set $A_c(u)=0$ for $|u|\ge1$. Substituting $v=\sqrt{1-u^2}\,\tau$ and using
$n\ge3$ together with Euler's beta integral gives, uniformly in $c$ and $u$,
\begin{align}
 |A_c(u)|
 &\le m\int_{-\sqrt{1-u^2}}^{\sqrt{1-u^2}}(1-u^2-v^2)^{(n-4)/2}\dd v\notag\\
 &=m(1-u^2)^{(n-3)/2}\int_{-1}^1(1-\tau^2)^{(n-4)/2}\dd\tau
 \le m\frac{\sqrt\pi\,\Gamma((n-2)/2)}{\Gamma((n-1)/2)}=:m_0,
 \label{eq:transverse-bound}
\end{align}
with the same bound holding when $E_q$ is replaced by $|E_q|$. By Tonelli's
theorem and the translation $\tau=u-ac$,
\begin{equation}\label{eq:dct-integrability}
\begin{split}
 \int_\D|\gamma_c(z)|^{q-2}|E_q(z)|K_q(z)\dd A(z)
 &\le m_0\int_{-1}^1|u-ac|^{q-2}\dd u\\
 &\le m_0\int_{-1-a}^{1+a}|\tau|^{q-2}\dd\tau
 =\frac{2m_0(1+a)^{q-1}}{q-1}<\infty,
\end{split}
\end{equation}
since $q>1$. Thus the right-hand side of \eqref{eq:bulk-curvature}, which we
denote by $J_q(c)$, converges absolutely. By Fubini's theorem and the same
translation,
\begin{equation}\label{eq:dct-translate}
 F_{q,\varepsilon}''(c)
 =\int_{-1-a}^{1+a}\Phi_\varepsilon''(\tau)A_c(\tau+ac)\dd\tau,\qquad
 J_q(c)=q(q-1)\int_{-1-a}^{1+a}|\tau|^{q-2}A_c(\tau+ac)\dd\tau.
\end{equation}
Consequently,
\begin{equation}\label{eq:dct-uniform}
 \sup_{-1<c<1}|F_{q,\varepsilon}''(c)-J_q(c)|
 \le m_0\int_{-1-a}^{1+a}
 \left|\Phi_\varepsilon''(\tau)-q(q-1)|\tau|^{q-2}\right|\dd\tau.
\end{equation}
By \eqref{eq:regularization-bound}, the integrand on the right vanishes
almost everywhere as $\varepsilon\to 0$ and is dominated by
$q^2|\tau|^{q-2}\in L^1(-1-a,1+a)$. Dominated convergence therefore gives
$F_{q,\varepsilon}''\to J_q$ uniformly on $(-1,1)$, so $J_q$ is continuous.
Passing to the limit as $\varepsilon\to 0$ in
\[
 F_{q,\varepsilon}(c)-F_{q,\varepsilon}(c_0)
 =\int_{c_0}^{c}F_{q,\varepsilon}'(\tau)\dd\tau,\qquad
 F_{q,\varepsilon}'(c)-F_{q,\varepsilon}'(c_0)
 =\int_{c_0}^{c}F_{q,\varepsilon}''(\tau)\dd\tau
\]
for $c_0,c\in(-1,1)$ yields $F_q'=G_q$ and $F_q''=J_q$, completing the proof.
\end{proof}

The proof also gives the first derivative: for every $q>1$,
\begin{equation}\label{eq:first-derivative}
 F_q'(c)=-q\int_\D
 \sgn(\gamma_c(z))|\gamma_c(z)|^{q-1}B_q(z)K_q(z)\dd A(z)
 \qquad(-1<c<1).
\end{equation}
We now turn to the sign of the weight in \eqref{eq:bulk-curvature}.

\begin{lemma}\label{lem:positive}
For $n\ge3$, $0<r<1$, $q>1$, and
$\nu=nq/2-n+1$, the function $E_q$ defined in \eqref{eq:Eq} satisfies
$E_q(z)>0$ for every $z\in\D$.
\end{lemma}

\begin{proof}
The elementary identity
\begin{equation}\label{eq:geometric-ratio}
 \Delta_r(s)-(1-|z|^2)=(r-s)^2+t^2\ge0
\end{equation}
gives
\[
 0<\frac{1-|z|^2}{\Delta_r(s)}\le1\qquad(z\in\D).
\]
If $\nu<0$, the term subtracted in \eqref{eq:Eq} is negative, so
$E_q>B_q^2\ge0$. If $\nu=0$, then $E_q=a^2>0$. Suppose
$\nu>0$, which is equivalent to $q>2-2/n$. Expanding $B_q(z)^2$ in
\eqref{eq:Eq} and using $2(\nu-q+1)=(n-2)(q-2)$ gives
\begin{equation}\label{eq:E-positive}
 E_q(z)=a^2+\frac{2r\nu}{n-2}\frac{1-|z|^2}{\Delta_r(s)}
       \left(2a+r(q-2)\frac{1-|z|^2}{\Delta_r(s)}\right).
\end{equation}
If $q\ge2$, the parenthetical factor is at least $2a>0$.
If $2-2/n<q<2$, then since $\frac{1-|z|^2}{\Delta_r(s)}\le1$ and $n\ge3$,
\[
 2a+r(q-2)\frac{1-|z|^2}{\Delta_r(s)}
 \ge 2a+r(q-2)=r\left(q-\frac4n\right)>r\left(2-\frac6n\right)\ge0.
\]
Hence $E_q(z)> 0$ in all cases.
\end{proof}

\begin{proof}[Proof of Theorem~\ref{thm:convexity}]
Continuity and evenness were established in
Section~\ref{sec:reduction}, and $F_q\in C^2(-1,1)$ by
Proposition~\ref{prop:curvature}. In \eqref{eq:bulk-curvature} we have
$q(q-1)>0$, $K_q>0$, and $E_q>0$ by Lemma~\ref{lem:positive}, while
$|\gamma_c|^{q-2}>0$ off the zero-area set $\{\gamma_c=0\}$. Hence
$F_q''(c)>0$ for $-1<c<1$.
\end{proof}

\begin{proof}[Proof of Theorem~\ref{thm:main}]
Since $F_q$ is even and strictly convex on $(-1,1)$, we have $F_q'(0)=0$ and
$F_q'(c)=\int_0^c F_q''(\tau)\dd\tau>0$ for $0<c<1$. By continuity at $c=1$,
$F_q$ is strictly increasing on $[0,1]$. Combined with \eqref{eq:c-reduction}
and \eqref{eq:duality}, this establishes that $c_{n,p}(x;\ell)$ depends only on
$|x|$ and $|\ell\cdot n_x|$, the strict ordering \eqref{eq:ordering}, the
extremizing directions, and $c_{n,p}(x)=c_{n,p}(x;n_x)$.

To prove \eqref{eq:norm} we take $c=1$, so that $\gamma_1=s-a$, and
integrate first in $t$:
\begin{equation}\label{eq:marginal}
 \frac{n-2}{2\pi}
 \int_{-\sqrt{1-s^2}}^{\sqrt{1-s^2}}
 (1-s^2-t^2)^{(n-4)/2}\dd t
 =\frac{\Gamma(n/2)}{\sqrt\pi\,\Gamma((n-1)/2)}
                       (1-s^2)^{(n-3)/2}.
\end{equation}
This follows from the substitution $t=\sqrt{1-s^2}\,\tau$, Euler's
beta integral, and $\Gamma(n/2)=\frac{n-2}{2}\Gamma((n-2)/2)$.
Inserting \eqref{eq:marginal} into $F_q(1)$ and then into
\eqref{eq:c-reduction} gives \eqref{eq:norm}.

At $x=0$, differentiating \eqref{eq:poisson} directly (or setting
$x=0$ in \eqref{eq:transformed-gradient}) gives $\nabla_x P(0,\zeta)=n\zeta$,
so by rotation invariance all directions have the same constant, and by
\eqref{eq:slicing} and \eqref{eq:marginal},
\begin{align*}
 \int_{\Sph^{n-1}}|\zeta\cdot\ell|^q\dd\sigma
 &=\frac{\Gamma(n/2)}{\sqrt\pi\,\Gamma((n-1)/2)}
      \int_{-1}^1 |s|^q(1-s^2)^{(n-3)/2}\dd s\\
 &=\frac{\Gamma(n/2)\Gamma((q+1)/2)}
             {\sqrt\pi\,\Gamma((n+q)/2)}.
\end{align*}
Taking the $q$th root and multiplying by $n$ we obtain
\eqref{eq:center}.
\end{proof}

\begin{proof}[Proof of Proposition~\ref{prop:equality}]
The continuous derivative kernel $K$ is not identically zero, so
$\|K\|_q>0$. Since $(q-1)p=q$, the function in
\eqref{eq:extremizer} satisfies
\[
 \|f\|_p^p=
 \frac{\int |K|^{(q-1)p}\dd\sigma}{\|K\|_q^{(q-1)p}}
 =\frac{\int |K|^q\dd\sigma}{\|K\|_q^q}=1.
\]
Moreover, by \eqref{eq:duality},
\[
 D_\ell P[f](x)=\int Kf\dd\sigma
 =\frac{\int |K|^q\dd\sigma}{\|K\|_q^{q-1}}=\|K\|_q=c_{n,p}(x;\ell).
\]
Equality in H\"older's inequality requires $|f|^p$ to be proportional to
$|K|^q$, and equality in the signed pairing requires $f$ to have the sign
of $K$ almost everywhere where $K\ne0$. Normalization determines the
constant and also forces $f=0$ where $K=0$. Thus $f$ is unique up to null sets, and the statement about $-f$
follows by symmetry.

Suppose now that $\|f\|_p=1$ and
$|\nabla P[f](x)|=c_{n,p}(x)$. Then the gradient is nonzero. Choose $\ell$ in its direction. Then
\[
 c_{n,p}(x)=|\nabla P[f](x)|=D_\ell P[f](x)
 \le c_{n,p}(x;\ell)\le c_{n,p}(x).
\]
Equality holds throughout. If $x=0$, the first part of the proof
shows that $f$ has the form \eqref{eq:extremizer} for this $\ell$, and
conversely every such function satisfies $|\nabla P[f](0)|\ge D_\ell P[f](0)=c_{n,p}(0;\ell)=c_{n,p}(0)$.
If $x\ne0$, the strict ordering
\eqref{eq:ordering} forces $\ell=\pm n_x$, and the first part of the
proof shows that $f$ is one of the two extremal functions for
$\ell=n_x$. Conversely, each of these attains
$c_{n,p}(x;n_x)=c_{n,p}(x)$.
\end{proof}

\begin{proof}[Proof of Corollary~\ref{cor:hardy}]
By \cite[Theorem~6.13]{ABR}, $U=P[f]$ for a unique real
$f\in L^p(\Sph^{n-1})$, and $\|U\|_{h^p}=\|f\|_p$. The inequality
\eqref{eq:hardy} and its sharpness therefore follow from the
definition of $c_{n,p}(x)$, and Theorem~\ref{thm:main} identifies this
constant with the radial one. If $U\not\equiv0$ and equality holds at
some $x\ne0$, then $|\nabla P[g](x)|=c_{n,p}(x)$ for $g=f/\|f\|_p$,
and by Proposition~\ref{prop:equality} $g$ is one of the two extremal
functions for $\ell=n_x$. The converse is immediate.
\end{proof}

\begin{proof}[Proof of Corollary~\ref{cor:endpoints}]
Fix $x\ne0$ and write $K_\ell(\zeta)=D_\ell P(x,\zeta)$, a continuous
function on $\Sph^{n-1}$. Since $\zeta\mapsto\nabla_x P(x,\zeta)$ is
continuous and hence bounded on $\Sph^{n-1}$ for each fixed $x\in\B^n$,
we may differentiate under the integral sign in \eqref{eq:poisson} even
when $f\in L^1(\Sph^{n-1})$, obtaining
\[
 c_{n,\infty}(x;\ell)=\|K_\ell\|_1,\qquad
 c_{n,1}(x;\ell)=\|K_\ell\|_\infty .
\]
The first norm is attained for $f=\sgn K_\ell$; the second is
approached by normalized indicator functions of small spherical caps
centred at a point where $|K_\ell|$ is maximal. Moreover,
$c_{n,p}(x)=\max_{|\ell|=1}c_{n,p}(x;\ell)$ for $p\in\{1,\infty\}$, as
in \eqref{eq:duality}.

Let $|\ell_1\cdot n_x|\le|\ell_2\cdot n_x|$. By
Theorem~\ref{thm:main} and \eqref{eq:duality},
$\|K_{\ell_1}\|_q\le\|K_{\ell_2}\|_q$ for all $1<q<\infty$. For a
bounded measurable function $g$ on a measure space of total mass one,
$\|g\|_q\to\|g\|_1$ as $q\to1$ and $\|g\|_q\to\|g\|_\infty$ as
$q\to\infty$. Passing to these limits we obtain the asserted ordering
for $p=\infty$ and $p=1$, and hence $c_{n,p}(x)=c_{n,p}(x;n_x)$.

Passing to the limit $q\to 1$ in \eqref{eq:norm} by dominated
convergence (as $\Delta_r(s)$ is bounded away from $0$ and $\infty$ on $[-1,1]$)
yields the formula for $c_{n,\infty}(x)$. Finally, by
\eqref{eq:transformed-gradient} with $x=re_1$ and $\ell=e_1$,
\[
 c_{n,1}(x)=\|K_{e_1}\|_\infty
 =\frac{n}{(1-r^2)^n}\max_{-1\le s\le1}\Delta_r(s)^{n/2}|s-a| .
\]
On $[-1,a]$ both $\Delta_r(s)^{n/2}$ and $a-s$ are decreasing, and on
$[a,1]$ the product is at most $\Delta_r(a)^{n/2}(1-a)$, which is smaller
than its value $(1+r)^n(1+a)$ at $s=-1$. Therefore
\[
 c_{n,1}(x)=\frac{n(1+r)^n(1+a)}{(1-r^2)^n}
 =\frac{n+(n-2)r}{(1-r)^n}.\qedhere
\]
\end{proof}

\section*{Declarations}

\noindent\textbf{Competing interests.}
The authors have no relevant financial or non-financial interests to disclose,
and declare that there is no conflict of interest.

\medskip
\noindent\textbf{Data availability.}
Data sharing is not applicable to this article as no datasets were generated or
analysed during the current study.

\medskip
\noindent\textbf{Author contributions.}
Both authors contributed equally to the research and preparation of the
manuscript, and read and approved the final version.

\end{document}